\documentclass[11pt]{amsart}
\usepackage[a4paper,margin=30mm]{geometry}
\usepackage{amsmath,amssymb,amsthm,mathtools,booktabs,array,enumitem,microtype,graphicx}
\usepackage[T1]{fontenc}
\usepackage{lmodern}
\usepackage[hidelinks]{hyperref}
\newtheorem{theorem}{Theorem}[section]
\newtheorem{proposition}[theorem]{Proposition}
\newtheorem{lemma}[theorem]{Lemma}

\theoremstyle{remark}\newtheorem{remark}[theorem]{Remark}\newtheorem{example}[theorem]{Example}
\theoremstyle{definition}\newtheorem{definition}[theorem]{Definition}
\newcommand{\R}{\mathbb R}\newcommand{\E}{\mathcal E}\newcommand{\BF}{\mathrm{BF}}
\newcommand{\Dom}{\mathrm D}\newcommand{\ip}[2]{\langle #1,#2\rangle}

\title{Transport--diffusion equations with Bernstein-type dissipation}

\author[L. Abadias]{Luciano Abadias}
	\address[L. Abad\'ias]{Departamento de Matem\'aticas, Instituto Universitario de Matem\'aticas y Aplicaciones, Universidad de Zaragoza, 50009 Zaragoza, Spain}
	\email{labadias@unizar.es}

\author[S. Rueda]{Silvia Rueda}
	\address[S. Rueda]{Departamento de Matem\'atica, Universidad del B\'io-B\'io, Concepci\'on, Chile.}
	\email{sruedas@ubiobio.cl}
	
\thanks{First author has been partially supported by Projects PID2022-137294NB-I00 and PID2025-169474NB-C22, DGI-FEDER, of the MCYTS, and Projects E48\_23R and E48\_26R, D.G. Arag\'on, Universidad de Zaragoza, Spain}

\subjclass[2020]{35Q86, 35B40, 47D07, 47A60}
	
	\keywords{Transport–diffusion equations, Bernstein functions, Nonlocal dissipation, Nash type inequalities, \(L^p\)-decay estimates.}

\begin{document}\maketitle

\begin{abstract}
We develop a unified $L^p$ theory for transport-diffusion equations whose dissipative part is obtained by applying a Bernstein function $g$ to a non-negative operator $A$. The framework is not restricted either to fractional powers or to the Laplacian. It applies to submarkovian semigroups and is then developed for the Laplacian, Hermite and Ornstein-Uhlenbeck operators.  Our first result is an $L^p$ dissipative principle for $g(A)$.  We obtain it by two complementary methods, a pointwise argument based on integral kernels and the L\'evy-Khintchine representation, and an abstract Dirichlet-form argument based on Bernstein subordination and the Stroock-Varopoulos inequality.  We combine this structure with the transfer of Nash inequalities under subordination.  In schematic form, a Nash profile $D_A$ for $A$ produces a subordinated profile $D_{g,A}$ governed by $g\circ D_A$, which yields quantitative $L^p$ decay for the corresponding equation. This separates the contributions of the base operator, the Bernstein function and the spectral structure, and leads to different regimes for the Laplacian, Hermite and Ornstein-Uhlenbeck settings.  We also prove global weak $L^p$ solvability for these models for arbitrary Bernstein functions, without imposing power-type growth at infinity. Consequently the theory covers, within the same framework, fractional powers, logarithmic dissipation, bounded Bernstein dissipation and relativistic powers.
\end{abstract}

\section{Introduction}
Transport--diffusion equations interpolate between two classical mechanisms: transport by a divergence-free velocity field and parabolic dissipation.  At the most familiar level one has
\[
 \partial_t f+u\cdot\nabla f=\sigma\Delta f,
\]
whose dissipative part is generated by the heat semigroup.  In the surface quasi-geostrophic model, the inviscid active scalar formulation and the possible formation of sharp fronts were emphasized in the seminal work of Constantin, Majda and Tabak \cite{ConstantinMajdaTabak}.  Adding the ordinary Laplacian gives the standard viscous/parabolic member of the family.  Replacing $-\Delta$ by a fractional power $(-\Delta)^\alpha$ leads to the dissipative quasi-geostrophic scale
\[
 \partial_t f+u\cdot\nabla f=-\sigma(-\Delta)^\alpha f,
 \qquad 0<\alpha\le1,
\]
which makes visible the competition between transport and the order of dissipation.  Global weak solutions and maximum principles in this fractional setting go back to Resnick and subsequent work. The supercritical/subcritical distinction and the threshold $\alpha=1/2$ play a central role in Constantin--Wu and the later quasi-geostrophic literature \cite{CaffarelliVasseur, ConstantinWu,CordobaCordoba,Marchand,Resnick}.  Thus fractional powers provide a natural first non-local extension of the classical heat-diffusion problem.

The functional-analytic approach of de la Llave and Valdinoci \cite{deLaLlaveValdinoci} shows that much of the $L^p$ mechanism can be separated from the Fourier representation of a particular fractional power.  The purpose of the present paper is to move simultaneously in two directions.  On the one hand, we replace the power function by a general Bernstein function $g$, thereby including both power-like and genuinely non-power dissipations.  On the other hand, we do not restrict the base operator to $-\Delta$: we develop the theory for a general symmetric submarkovian semigroup and then study in detail the Laplacian, Hermite and Ornstein--Uhlenbeck realizations.  This broader viewpoint allows us to identify which parts of the transport--diffusion theory are consequences of submarkovianity and Bernstein subordination, which depend on the Nash geometry of the underlying operator, and which reflect additional spectral information.

The paper has three principal goals. First, we identify an $L^p$ dissipative mechanism for $g(A)$ which is stable under Bernstein subordination and is not tied to a Fourier representation or to a particular power of a differential operator.  More precisely, for $1<p<\infty$ we develop two complementary proofs.  In the integral-kernel setting, the L\'evy--Khintchine representation leads to a pointwise inequality of C\'ordoba--C\'ordoba type and, in particular, to a direct dissipativity argument.  Independently, at the abstract level of a non-negative self-adjoint operator whose semigroup is symmetric and submarkovian, Bochner subordination and the Dirichlet-form Stroock--Varopoulos inequality give
\begin{equation}\label{eq:SVintro}
 \ip{g(A)f}{|f|^{p-2}f}\ge a\|f\|_p^p+
 \frac{4(p-1)}{p^2}\E_{g,0}(|f|^{p/2},|f|^{p/2}),
 \qquad 1<p<\infty.
\end{equation}
Here $a=g(0+)$ and $\E_{g,0}$ is the closed form associated with $g(A)-aI$.  The two arguments are genuinely different: the first retains a pointwise structure and is especially transparent for the concrete kernels considered below, whereas the second isolates the semigroup and form assumptions responsible for the $L^p$ inequality and therefore applies without an explicit kernel.  In this sense, the dissipative estimate is a structural consequence of submarkovianity and Bernstein subordination rather than a special feature of fractional powers.

Second, we combine this dissipative structure with the transfer of Nash inequalities under Bernstein subordination.  If the base operator $A$ is controlled by a Nash profile $D_A$, the subordinated form has, under the hypotheses recalled in Section~2, a profile which is schematically of the form
\[
        A\longmapsto D_A,
        \qquad
        g(A)\longmapsto D_{g,A}\ \text{governed by }g\circ D_A,
\]
up to the constants and rescaling made precise in \eqref{eq:gcomposeD}.  This converts functional-calculus information into quantitative information for the transport--diffusion equation.  Combining the subordinated Nash inequalities of Gentil--Maheux and Schilling--Wang \cite{GentilMaheux,SchillingWang} with \eqref{eq:SVintro}, we obtain quantitative decay in the full range $1<p<\infty$.  At dyadic exponents $p=2^j$ the Nash estimate is applied directly to $|f|^{p/2}$, and arbitrary exponents are then reached by interpolation between consecutive dyadic exponents, using the $L^1$ maximum principle below $p=2$.  The dyadic mechanism is related to that used for fractional powers in \cite{AbadiasMiana}, but here the decay profile is determined jointly by the base semigroup and by an arbitrary Bernstein function $g$.

A central point is that this abstraction does not erase the differences between the underlying models.  On the contrary, it separates three sources of information entering the estimates: the geometry and Nash profile of the base operator $A$, the transformation produced by $g$, and, when present, spectral information such as a gap.  We make this distinction explicit for
\[
        -\Delta,\qquad H=-\Delta+|x|^2,\qquad
        L_{OU}=-\Delta+x\cdot\nabla,
\]
and for Bernstein functions with substantially different behavior, including
\[
        g(\lambda)=\lambda^\alpha,\qquad
        g(\lambda)=\log(1+\lambda),\qquad
        g(\lambda)=\frac{\lambda}{1+\lambda},
\]
as well as relativistic powers.  The examples are therefore not merely illustrations of the abstract theory: they show how the same dissipative mechanism produces different quantitative regimes through the interaction between $A$, $g$ and the spectrum.  In particular, the Euclidean-type Nash behavior of the Laplacian and Hermite settings, the Gaussian/Ornstein--Uhlenbeck profile, and the effect of spectral gaps remain visible after subordination.

Third, we construct global weak solutions for every Bernstein function $g$ for each of these three model operators.  The velocity field is required to preserve the corresponding reference measure, so that the transport term has the appropriate cancellation.  No lower power-type growth condition on $g$ at infinity is needed for this weak theory.  In particular, logarithmic and bounded Bernstein dissipations are included.  This point is essential: the weak theory is not a consequence of a hidden fractional-smoothing assumption.  For instance, when $g(\lambda)=\lambda/(1+\lambda)$, the symbol remains bounded at high frequencies, so the subordinated semigroup cannot provide a positive-order high-frequency smoothing effect of the type used in derivative-recovering Duhamel arguments.  Nevertheless, the $L^p$ dissipative mechanism and the global weak construction remain available.  Thus weak solvability persists in a regime genuinely beyond the usual power-type smoothing framework.  In the Laplacian case, $g(-\Delta)$ is also the generator of a subordinate Brownian motion, and drift perturbations of such processes have been studied from the probabilistic viewpoint under assumptions such as a Gaussian component, scaling conditions or Kato-type hypotheses, see for instance, Chen--Dou \cite{ChenDou}.  Our weak construction is complementary to that theory: it is based on the Bernstein representation and the $L^p$ dissipative estimate and does not require heat-kernel bounds or a lower scaling assumption.

The class of Bernstein functions provides a natural setting for this program.  Besides fractional powers, it contains logarithmic and bounded examples as well as relativistic powers, among many other Laplace exponents of subordinators \cite{SchillingSongVondracek}.  The L\'evy--Khintchine representation and the associated Phillips functional calculus explain why positivity, contractivity and Dirichlet-form structures are compatible with subordination \cite{GomilkoTomilov, Phillips,Schilling1998}.  The precise functional-analytic assumptions, the sign convention, the reference measures and the definition of $g(A)$ are collected in Section~2. Here we only stress that the same abstract mechanism will subsequently be tested on base operators with genuinely different semigroup and spectral behavior.

In the concrete part of the paper we consider equations of the form
\begin{equation*}
 \partial_t f+u\cdot\nabla f=-\sigma g(A)f,
 \qquad \sigma>0,
\end{equation*}
for the Laplacian, Hermite and Ornstein--Uhlenbeck realizations.  For the first two, the reference measure is Lebesgue measure and the transport cancellation is the usual incompressibility condition.  For the Ornstein--Uhlenbeck operator, the natural reference measure is the invariant Gaussian measure and the corresponding weighted incompressibility condition is used.  These details, together with the consistent $L^p$ realizations of the semigroups, are fixed in the preliminaries.

The paper is organized as follows. Section 2 fixes the semigroup convention, the underlying measure spaces, Bernstein functional calculus and the Nash framework. Section 3 establishes the $L^p$ dissipative inequalities by the pointwise and Dirichlet-form/Stroock--Varopoulos methods. Section 4 proves global weak existence for the Laplacian, Hermite and Ornstein--Uhlenbeck realizations under the transport cancellation associated with the reference measure. Section 5 combines dissipation with subordinated Nash inequalities and obtains quantitative decay for the whole range $1<p<\infty$. Finally, Section 6 computes and compares the resulting profiles for the three base operators and for fractional, logarithmic, bounded and relativistic Bernstein functions.

\section{Preliminaries: semigroups, Bernstein functions and Nash inequalities}
We collect in this section the notation and the functional-analytic assumptions used in the rest of the paper. We prefer to state them explicitly, since later we shall move between the Euclidean problem on $\R^n$ and an abstract symmetric semigroup setting.

Let $(X,\mathcal M,\mu)$ be a $\sigma$-finite measure space, where $\mathcal M$ denotes the underlying $\sigma$-algebra. For $1\le p\le\infty$ we write
\[
    L^p(\mu):=L^p(X,\mathcal M,\mu)
\]
and $\|\cdot\|_p=\|\cdot\|_{L^p(\mu)}$ whenever there is no possibility of confusion. All functions are real-valued in the dissipativity arguments, and the corresponding complex-valued statements follow by the usual real-part formulation. The symbol $\langle\cdot,\cdot\rangle_2$ always denotes the real $L^2(\mu)$ inner product. Domains of unbounded operators are denoted by $D(\cdot)$. We distinguish carefully between the non-negative operator $A$ and the infinitesimal generator $-A$ of the semigroup. Thus, for example, in the Euclidean case $A=-\Delta$ and the infinitesimal generator is $\Delta$.

\subsection{The underlying semigroup and the sign convention}
Let $(X,\mathcal M,\mu)$ be a $\sigma$-finite measure space and put
\[
    \langle f,h\rangle_2:=\int_X f(x)h(x)\,d\mu(x)
\]
for real-valued functions in $L^2(X,\mu)$. Let $A:D(A)\subset L^2(X,\mu)\to L^2(X,\mu)$ be a densely defined non-negative self-adjoint operator. Equivalently,
\[
    \sigma(A)\subset[0,\infty),\qquad
    \langle Af,f\rangle_2\ge0\quad(f\in D(A)).
\]
By the spectral theorem, $-A$ generates the self-adjoint contraction semigroup
\[
    T(t):=e^{-tA},\qquad t\ge0.
\]
We assume, unless explicitly stated otherwise, that $(T(t))_{t\ge0}$ is submarkovian, namely, it is positivity preserving and
\[
   0\le f\le1\quad\Longrightarrow\quad 0\le T(t)f\le1,
   \qquad t\ge0.
\]
Consequently $T(t)$ extends consistently to a contraction on $L^p(X,\mu)$ for every $1\le p\le\infty$. When $1\le p<\infty$, the same notation $T(t)$ is used for its strongly continuous realization on $L^p(X,\mu)$.

For later use we recall two consequences. First, for every $1\le p\le\infty$,
\begin{equation*}
   \|T(t)f\|_p\le \|f\|_p,\qquad t\ge0.
\end{equation*}
Second, if $1<p<\infty$, the generator associated with the $L^p$ semigroup is accretive.  From now on we use the same notation $A$ for this generator whenever the ambient space $L^p(X,\mu)$ is clear from the context, thus $D(A)$ denotes its domain in that ambient space.  With this convention,
\begin{equation*}
  \int_X |f|^{p-2}f\,Af\,d\mu\ge0,
  \qquad f\in D(A)\subset L^p(X,\mu).
\end{equation*}
Likewise, after Bernstein subordination, $g(A)$ denotes the generator of the subordinated semigroup on the ambient $L^p$ space.  This convention is consistent on intersections of the corresponding $L^p$ spaces.  Whenever the Hilbert-space spectral calculus or a quadratic form is used, $A$, $g(A)$ and their fractional powers refer instead to the non-negative self-adjoint operators on $L^2(X,\mu)$. This will always be clear from the occurrence of the $L^2$ inner product, a spectral integral, or a form domain.

The closed symmetric form associated with $A$ is
\[
    \mathcal E_A(h,k):=\langle A^{1/2}h,A^{1/2}k\rangle_2,
    \qquad h,k\in D(A^{1/2}).
\]
In particular, $\mathcal E_A(h,h)=\|A^{1/2}h\|_2^2$. The submarkovian hypothesis is equivalent, in this symmetric setting, to the Markov property of this closed form.

\begin{example}\label{ex:base-generators}
The three concrete operators used later fit the preceding convention as follows.
\begin{enumerate}[label=\rm(\roman*)]
\item \emph{Laplacian.} On $L^2(\R^n,dx)$ we take
\[
 A=-\Delta,\qquad D(A)=H^2(\R^n).
\]
Then $T(t)=e^{t\Delta}$ is the heat semigroup and
\[
 T(t)f(x)=\int_{\R^n}K_t^\Delta(x,y)f(y)\,dy,
 \qquad
 K_t^\Delta(x,y)=(4\pi t)^{-n/2}
 \exp\!\left(-\frac{|x-y|^2}{4t}\right).
\]
It is a symmetric Markov semigroup on $L^2(\R^n,dx)$ and extends consistently as a contraction semigroup to every $L^p(\R^n,dx)$, $1\le p\le\infty$.

\item \emph{Hermite operator.} On $L^2(\R^n,dx)$ we consider
\[
 H=-\Delta+|x|^2
\]
with its standard non-negative self-adjoint realization. Its eigenvalues are
$2|\alpha|+n$, $\alpha\in\mathbb N_0^n$, and the corresponding Hermite
functions form an orthonormal basis of $L^2(\R^n,dx)$.  The Hermite
semigroup $T_H(t)=e^{-tH}$ is given by
\[
 T_H(t)f(x)=\int_{\R^n}K_t^H(x,y)f(y)\,dy,
\]
where Mehler's kernel is
\[
 K_t^H(x,y)
 =\frac{1}{(2\pi\sinh 2t)^{n/2}}
 \exp\!\left[
 -\frac12\coth(2t)\bigl(|x|^2+|y|^2\bigr)
 +\frac{x\cdot y}{\sinh 2t}
 \right],
 \qquad t>0.
\]
In particular, $K_t^H(x,y)=K_t^H(y,x)\ge0$.  The semigroup is
submarkovian and therefore extends consistently as a contraction to
$L^p(\R^n,dx)$, $1\le p\le\infty$.  It is not conservative: the
potential $|x|^2$ produces killing.

\item \emph{Ornstein--Uhlenbeck operator.} Let
\[
 d\gamma(x)=\rho_\gamma(x)\,dx,\qquad
 \rho_\gamma(x)=(2\pi)^{-n/2}e^{-|x|^2/2},
\]
be the standard Gaussian probability measure. On $L^2(\R^n,\gamma)$
we take
\[
 L_{OU}=-\Delta+x\cdot\nabla .
\]
Then $-L_{OU}=\Delta-x\cdot\nabla$ generates the symmetric Markov
Ornstein--Uhlenbeck semigroup.  Its Mehler representation is
\[
 T_{OU}(t)f(x)
 =\int_{\R^n}
 f\!\left(e^{-t}x+\sqrt{1-e^{-2t}}\,y\right)\,d\gamma(y),
 \qquad t\ge0.
\]
Equivalently, writing the semigroup as an integral operator with
respect to its invariant measure,
\[
 T_{OU}(t)f(x)
 =\int_{\R^n}K_t^{OU}(x,y)f(y)\,d\gamma(y),
\]
where
\[
 K_t^{OU}(x,y)
 =(1-e^{-2t})^{-n/2}
 \exp\!\left(
 \frac{2e^{-t}x\cdot y-e^{-2t}(|x|^2+|y|^2)}
 {2(1-e^{-2t})}
 \right),
 \qquad t>0.
\]
Thus $K_t^{OU}(x,y)=K_t^{OU}(y,x)\ge0$ and
\[
 \int_{\R^n}K_t^{OU}(x,y)\,d\gamma(y)=1.
\]
With this normalization,
\[
 \sigma(L_{OU})=\{0,1,2,\ldots\}.
\]
The semigroup extends consistently as a contraction to every
$L^p(\R^n,\gamma)$, $1\le p\le\infty$.
\end{enumerate}
The different reference measures are important. In particular, the
cancellation of a transport term is expressed by $\nabla\cdot u=0$
for the Laplacian and Hermite operators, whereas for the
Ornstein--Uhlenbeck operator it is expressed by
$\nabla\cdot(\rho_\gamma u)=0$.
\end{example}

\subsection{Bernstein functions and the operator $g(A)$}
A function $g:(0,\infty)\to[0,\infty)$ is called a Bernstein function if $g\in C^\infty(0,\infty)$ and
\[
 (-1)^{k-1}g^{(k)}(\lambda)\ge0,
 \qquad \lambda>0,\quad k\in\mathbb N.
\]
Equivalently \cite[Theorem 3.2]{SchillingSongVondracek}, there are uniquely determined $a,b\ge0$ and a positive Radon measure $\nu$ on $(0,\infty)$ such that
\[
 \int_{(0,\infty)}(1\wedge s)\,\nu(ds)<\infty
\]
and the corresponding L\'evy--Khintchine representation of $g$ is
\begin{equation*}
 g(\lambda)=a+b\lambda+\int_{(0,\infty)}(1-e^{-s\lambda})\,\nu(ds).
\end{equation*}
We write $g\sim(a,b,\nu)$.  In particular $a=g(0+)$, and $g$ is increasing and concave, hence $g(\lambda)\le C_g(1+\lambda)$.

We recall explicitly why $g(A)$ is well defined.  In the present Hilbert-space setting, where $A$ is non-negative and self-adjoint, the spectral theorem gives the closed operator
\[
 g(A)f=\int_{[0,\infty)}g(\lambda)\,dE_A(\lambda)f,
\]
with domain
\[
 D(g(A))=\left\{f\in L^2(\mu):\int_{[0,\infty)}g(\lambda)^2\,d\langle E_A(\lambda)f,f\rangle<\infty\right\}.
\]
This is the most economical definition under our standing self-adjointness hypothesis.  It is, however, compatible with a substantially more general semigroup functional calculus.  If $-A$ is merely the generator of a bounded $C_0$-semigroup on a Banach space, Bochner--Phillips subordination defines the generator associated with every Bernstein function, see Phillips \cite{Phillips}, Schilling \cite{Schilling1998}, and the monograph of Schilling--Song--Vondra\v{c}ek \cite[Chapter 13]{SchillingSongVondracek}.  The functional-calculus viewpoint, composition rules and permanence properties for general generators are developed further by Gomilko--Haase--Tomilov \cite{GomilkoHaaseTomilov}, Gomilko--Tomilov \cite{GomilkoTomilov} and Batty--Gomilko--Tomilov \cite{BattyGomilkoTomilov}.  Thus the notation $g(A)$ used below agrees with the standard Bernstein/Hille--Phillips calculus whenever both constructions apply.

On $D(A)$ the spectral definition agrees with the corresponding Phillips representation of $g(A)$,
\begin{equation}\label{eq:Phillips}
 g(A)f=af+bAf+\int_{(0,\infty)}(I-T(s))f\,\nu(ds),
 \qquad f\in D(A),
\end{equation}
where the integral is a Bochner integral.  Moreover
\[
 S_g(t):=e^{-tg(A)}
\]
is the semigroup subordinated to $T(t)=e^{-tA}$: there is a convolution semigroup $(\eta_t^g)_{t\ge0}$ of sub-probability measures on $[0,\infty)$ such that
\begin{equation*}
 S_g(t)f=\int_{[0,\infty)}T(s)f\,\eta_t^g(ds),
 \qquad
 \int_{[0,\infty)}e^{-\lambda s}\eta_t^g(ds)=e^{-tg(\lambda)}.
\end{equation*}
Consequently symmetry, positivity and the submarkovian property are inherited by the subordinated semigroup.  This observation is the structural reason why the $L^p$ inequalities below hold for arbitrary Bernstein functions and not only for powers.

Put $g_0(\lambda)=g(\lambda)-g(0+)$.  We write
\[
 \mathcal E_{g,0}(h,k)=\langle g_0(A)^{1/2}h,g_0(A)^{1/2}k\rangle_2
\]
for the closed form of $g_0(A)$.  Then
\begin{equation*}
 \langle g(A)h,h\rangle_2=g(0+)\|h\|_2^2+\mathcal E_{g,0}(h,h).
\end{equation*}

\subsection{Super-Poincar\'e and Nash inequalities under subordination}
We shall use the functional inequalities associated with the semigroup $e^{-tA}$.  Since the terminology is not completely uniform in the literature, we record the precise convention used here.

\begin{definition}
Let $A\ge0$ be self-adjoint with quadratic form $\mathcal E_A$.  We say that $A$ satisfies a \emph{super-Poincar\'e inequality} with rate $\beta:(0,\infty)\to(0,\infty)$ if
\begin{equation}\label{eq:SPI}
 \|h\|_2^2\le r\,\mathcal E_A(h,h)+\beta(r)\|h\|_1^2,
 \qquad r>0,
\end{equation}
for every $h\in D(A^{1/2})\cap L^1(\mu)$.  The rate may always be replaced by a decreasing one.  When $\beta(r)\asymp r^{-n/2}$, \eqref{eq:SPI} is equivalent, up to constants, to the usual Euclidean Nash inequality.
\end{definition}

Equivalently, one may encode \eqref{eq:SPI} by a Nash function $D$, which may be chosen as
\[
 D(x)=\sup_{\lambda>0}\lambda\left(1-\frac{\beta(1/\lambda)}{x}\right)_+,
 \qquad x>0,
\]
where $r_+=\max\{r,0\}$. Then
\begin{equation*}
 \mathcal E_A(h,h)\ge \|h\|_2^2D\!\left(\frac{\|h\|_2^2}{\|h\|_1^2}\right).
\end{equation*}
The passage between super-Poincar\'e, Nash and ultracontractive estimates is classical, see Coulhon \cite{Coulhon} and Gentil--Maheux \cite{GentilMaheux}.  This formulation is useful because subordination acts directly on the rate.

By Gentil--Maheux \cite[Theorems~1.1 and~1.2]{GentilMaheux}, if \eqref{eq:SPI} holds and $g$ is a nonconstant Bernstein function, then
\[
 \|h\|_2^2\le \frac{1}{g(\lambda)}\mathcal E_g(h,h)
       +\beta(1/\lambda)\|h\|_1^2,\qquad \lambda>0,
\]
where $\mathcal E_g$ is the closed form of $g(A)$. Taking also the lower bound $g(0+)I\le g(A)$ into account, an admissible Nash function for $g(A)$ is
\begin{equation}\label{eq:D}
 D_{g,\beta}(x)=\max\left\{g(0+),\,
 \sup_{\lambda>0}g(\lambda)
 \left(1-\frac{\beta(1/\lambda)}{x}\right)_+\right\}.
\end{equation}
This expression is equivalent to taking the supremum over $\rho=g(\lambda)$ in the range of $g$, together with the lower bound $g(0+)$. In particular, it applies when $g$ is bounded, and the constant case $g\equiv a$ is immediate, with $D_{g,\beta}\equiv a$. Thus
\begin{equation}\label{eq:Nash}
 \mathcal E_g(h,h)\ge \|h\|_2^2
 D_{g,\beta}\!\left(\frac{\|h\|_2^2}{\|h\|_1^2}\right),
\end{equation}
for $h\in D(g(A)^{1/2})\cap L^1(\mu)$, $h\ne0$.

For the concrete examples in Section~6 we use the following comparison, in the spirit of \cite{GentilMaheux,SchillingWang}:
\begin{equation}\label{eq:gcomposeD}
 (1-\varepsilon)g(D(\varepsilon x))\le D_{g,\beta}(x)\le g(D(x)),
 \qquad 0<\varepsilon<1,\quad x>0,
\end{equation}
where $g(0)=g(0+)$ and $D(x)$ is assumed finite (as in the examples below). Indeed, concavity and $g(0+)\ge0$ yield the upper bound by applying $t g(\lambda)\le g(t\lambda)$ for $0\le t\le1$ in \eqref{eq:D}. For the lower bound, if $D(\varepsilon x)>0$, take a maximizing sequence in the definition of $D(\varepsilon x)$ with $\beta(1/\lambda)<\varepsilon x$; along this sequence $\lambda$ is at least the quantity being maximized, and the factor in \eqref{eq:D} is at least $1-\varepsilon$. If $D(\varepsilon x)=0$ the lower bound follows from $D_{g,\beta}(x)\ge g(0+)$. This also explains why no unboundedness assumption on $g$ is needed here. More generally, for a given nondecreasing admissible Nash function $D_A$, the Nash inequality of Schilling--Wang \cite[Theorem~1]{SchillingWang} gives the lower profile $\frac12 g(D_A(x/2))$. The normalized plots in Section~6 illustrate the resulting growth regimes via the representative profiles $g\circ D_A$.

\section{$L^p$ dissipation: two proofs}
The purpose of this section is to isolate the estimate that will later be inserted into the transport--diffusion equation. We deliberately give two proofs. The first one is close to the pointwise argument used for fractional Laplacians and makes the L\'evy--Khintchine decomposition visible. The second one uses only the symmetric submarkovian structure and is therefore the appropriate proof in the abstract setting.

Throughout the section $1<p<\infty$.  Rather than imposing a single blanket regularity assumption on $f$, we state in each result explicit sufficient hypotheses under which all the terms occurring there are well defined.  The resulting inequalities can subsequently be extended to the corresponding natural form domains by the usual truncation and closed-form approximation.

\subsection{Direct kernel proof}
The assumptions of Section~2 imply that $T(s)=e^{-sA}$ is a symmetric positive contraction.  In many of the examples relevant to this paper it is represented by a non-negative integral kernel,
\begin{equation*}
 T(s) f(x)=\int_X k_s(x,y)f(y)\,d\mu(y),
\end{equation*}
with
\[
 k_s(x,y)=k_s(y,x),\qquad k_s(x,y)\ge0,
 \qquad \int_Xk_s(x,y)\,d\mu(y)\le1.
\]
Thus the symmetry of the abstract semigroup becomes symmetry of the kernel, positivity becomes $k_s\ge0$, and submarkovianity is precisely the mass bound in the last display.  If the semigroup is Markovian, equality holds in the mass identity.

In what follows we shall apply this kernel argument to the three model
operators introduced in Example~2.1, whose kernels and the corresponding
symmetry, positivity and submarkovian properties were described there.

The kernel representation also gives a pointwise inequality which is useful for
recovering the dyadic dissipation estimates by a second route.  We record it
explicitly for the three model operators.

\begin{proposition}[Pointwise Bernstein inequality]\label{prop:pointwise}
Let $(\mu,A)$ be one of the three pairs in Example~2.1, let
$g\sim(a,b,\nu)\in\BF$, and let $f\in\mathcal S(\mathbb R^n)$ be real-valued.
Then, for $\mu$-a.e. $x\in\mathbb R^n$,
\begin{equation}\label{eq:pointwiseBernstein}
 f(x)g(A)f(x)\ge \frac12 g(A)(f^2)(x)+\frac a2 f(x)^2.
\end{equation}
In particular, if $g(0+)=0$, then
\[
 f\,g(A)f\ge \frac12 g(A)(f^2)
 \qquad \mu\text{-a.e.}
\]
\end{proposition}
\begin{proof}
For every $s>0$, the kernel representation, positivity and the submarkovian
mass bound give
\begin{align*}
 f(x)(I-T(s))f(x)
 &\ge \frac12\bigl(I-T(s)\bigr)(f^2)(x).
\end{align*}
Indeed, this follows from $2f(x)(f(x)-f(y))\ge f(x)^2-f(y)^2$ after integration
against $k_s(x,y)\,d\mu(y)$, and the possible loss of mass contributes a
non-negative term.

For the local part one has, pointwise,
\[
 fAf-\frac12A(f^2)=|\nabla f|^2
\]
for $A=-\Delta$ and $A=L_{OU}=-\Delta+x\cdot\nabla$, whereas for
$H=-\Delta+|x|^2$,
\[
 fHf-\frac12H(f^2)=|\nabla f|^2+\frac12|x|^2f^2\ge0.
\]
Finally, apply the Phillips representation \eqref{eq:Phillips} of $g(A)$.  The constant
part satisfies
\[
 af^2-\frac12a f^2=\frac a2f^2,
\]
the local part is non-negative by the preceding identities, and the jump part
is non-negative by the semigroup inequality above.  This proves
\eqref{eq:pointwiseBernstein}.
\end{proof}

\begin{lemma}\label{lem:kernel}
Let $1<p<\infty$, $s>0$, and let $f\in L^p(X,\mu)$ be real-valued. Then
$|f|^{p-2}f\in L^{p'}(X,\mu)$ and $(I-T(s))f\in L^p(X,\mu)$, so that the duality product below is finite, and
\[
 \int_X |f|^{p-2}f\,(I-T(s))f\,d\mu\ge0.
\]
\end{lemma}
\begin{proof}
Symmetry gives
\begin{align*}
 \int_X |f|^{p-2}f(I-T(s))f\,d\mu
 &\ge\frac12\iint_{X\times X} k_s(x,y)(f(x)-f(y))\\
 &\quad\times\big(|f(x)|^{p-2}f(x)-|f(y)|^{p-2}f(y)\big)\,d\mu_xd\mu_y.
\end{align*}
The integrand is non-negative because $r\mapsto |r|^{p-2}r$ is increasing.  Loss of mass of a submarkovian kernel contributes an additional non-negative term.
\end{proof}

\begin{proposition}[Direct Bernstein dissipation]\label{prop:direct}
Let $1<p<\infty$ and $g\sim(a,b,\nu)\in\BF$.  Assume that $A$ is
accretive on $L^p(X,\mu)$.  If $f\in D(A)\subset L^p(X,\mu)$ is
real-valued, then Phillips' formula defines $g(A)f\in L^p(X,\mu)$ and
$|f|^{p-2}f\in L^{p'}(X,\mu)$.  In particular all the terms in the
following duality product are finite and
\[
 \int_X |f|^{p-2}f\,g(A)f\,d\mu\ge a\|f\|_p^p.
\]
\end{proposition}
\begin{proof}
Insert Phillips' representation \eqref{eq:Phillips}.  The constant term is $a\|f\|_p^p$, the $bA$ term is non-negative by accretivity, and every jump term is non-negative by Lemma~\ref{lem:kernel}.
\end{proof}

\begin{remark}\label{rem:two-routes-examples}
The Laplacian, Hermite and Ornstein--Uhlenbeck examples satisfy both sets of hypotheses used in this section: their semigroups have the explicit kernels described in Example~2.1, and at the same time they are symmetric submarkovian semigroups and hence generate Dirichlet forms.  Consequently both the kernel argument of Section~3.1 and the abstract form argument of Section~3.2 are available for all three model operators.  The two proofs are therefore genuinely alternative descriptions of the same dissipative mechanism in our main examples.
\end{remark}

\subsection{Dirichlet-form proof}
\begin{theorem}[Stroock--Varopoulos under Bernstein subordination]\label{thm:SV}
Let $A\ge0$ be self-adjoint on $L^2(X,\mu)$ and suppose that
$e^{-tA}$ is submarkovian.  Let $g\sim(a,b,\nu)\in\BF$,
$g_0=g-a$, and $1<p<\infty$.  If $f\in D(g(A))\subset L^p(X,\mu)$
is real-valued and
\[
        |f|^{p/2}\in D\bigl(g_0(A)^{1/2}\bigr)\subset L^2(X,\mu),
\]
where the latter is the $L^2$ form domain, then
$g(A)f\in L^p(X,\mu)$ and $|f|^{p-2}f\in L^{p'}(X,\mu)$, so that
the left-hand side below is well defined as the
$L^p$--$L^{p'}$ duality product.  Moreover,
\begin{equation}\label{eq:SV}
 \int_X g(A)f\,|f|^{p-2}f\,d\mu
 \ge a\|f\|_p^p+
 \frac{4(p-1)}{p^2}\E_{g,0}(|f|^{p/2},|f|^{p/2}).
\end{equation}
In particular,
\[
 \int_X g(A)f\,|f|^{p-2}f\,d\mu\ge a\|f\|_p^p.
\]
\end{theorem}
\begin{proof}
Set $B=g_0(A)$.  Since $g_0$ is a Bernstein function with $g_0(0)=0$, Bochner subordination gives
\[
        e^{-tB}=e^{-t g_0(A)}
        =\int_{[0,\infty)} e^{-sA}\,\eta_t^{g_0}(ds),
        \qquad t\ge0,
\]
where $\eta_t^{g_0}$ is a sub-probability measure (in fact a probability measure because $g_0(0)=0$).  Positivity and the $L^\infty$-contraction property are preserved under this integral, hence $(e^{-tB})_{t\ge0}$ is submarkovian.  Moreover, since $A$ is non-negative and self-adjoint on $L^2(X,\mu)$ and $g_0$ is real and non-negative on $[0,\infty)$, the spectral calculus shows that $B=g_0(A)$ is again non-negative and self-adjoint.  Thus $(e^{-tB})_{t\ge0}$ is a symmetric submarkovian semigroup, and its associated closed Dirichlet form is precisely
\[
        \E_{g,0}(h,h)
        =\|B^{1/2}h\|_2^2,
        \qquad h\in D(B^{1/2}).
\]

The precise result needed here is Theorem~1 of
Liskevich and Semenov~\cite{LiskevichSemenov}, applied to the
$L^p$ realization of $B$.  Indeed, $g(A)=aI+B$ on $L^p$, so that
$f\in D(g(A))=D(B)$ and $Bf=g(A)f-af\in L^p(X,\mu)$.
The cited theorem ensures, without any additional form-domain assumption,
that
\[
 k:=f|f|^{p/2-1}\in D(B^{1/2})\subset L^2(X,\mu)
\]
and yields
\begin{equation*}
 \int_X Bf\,|f|^{p-2}f\,d\mu
 \ge \frac{4(p-1)}{p^2}\|B^{1/2}k\|_2^2.
\end{equation*}
The form $\E_{g,0}$ is a Dirichlet form because $(e^{-tB})_{t\ge0}$
is symmetric and submarkovian.  Its normal-contraction property,
applied to the map $r\mapsto |r|$, shows that $|k|\in D(B^{1/2})$
and
\[
 \|B^{1/2}|k|\|_2^2\le \|B^{1/2}k\|_2^2.
\]
Since $|k|=|f|^{p/2}$, we conclude that
\begin{equation}\label{eq:SV-g0}
 \int_X Bf\,|f|^{p-2}f\,d\mu
 \ge \frac{4(p-1)}{p^2}
       \|B^{1/2}|f|^{p/2}\|_2^2
 =\frac{4(p-1)}{p^2}\E_{g,0}(|f|^{p/2},|f|^{p/2}).
\end{equation}
All terms are well defined: $Bf\in L^p(X,\mu)$ and
$|f|^{p-2}f\in L^{p'}(X,\mu)$, with
$\||f|^{p-2}f\|_{p'}=\|f\|_p^{p-1}$, while the
form-domain membership has just been established.
  Finally, since $g(A)=aI+g_0(A)$,
\[
 \int_X g(A)f\,|f|^{p-2}f\,d\mu
 =a\|f\|_p^p+
   \int_X g_0(A)f\,|f|^{p-2}f\,d\mu,
\]
and \eqref{eq:SV} follows from \eqref{eq:SV-g0}.
\end{proof}

\begin{remark}
The form formulation is essential: one should not assume that $f\in\Dom(g(A))$ implies $|f|^{p/2}\in\Dom(g(A))$. Theorem~1 of \cite{LiskevichSemenov} and the normal-contraction property instead show that $|f|^{p/2}$ belongs to the $L^2$ form domain $\Dom(g_0(A)^{1/2})$, with no extra assumption.
\end{remark}

\section{Weak $L^p$ existence for the three model operators}
The dissipativity theory is abstract, whereas a transport equation also needs a differential structure.  We therefore formulate weak existence on $\mathbb R^n$ for the three concrete self-adjoint operators introduced in Section~2.1.  This extends the purely Euclidean Laplacian statement while keeping all compatibility assumptions visible.

Let $(\mu,A)$ be one of
\begin{equation}\label{eq:modelpairs}
 (dx,-\Delta),\qquad (dx,H),\ H=-\Delta+|x|^2,
 \qquad (\gamma,L_{OU}),\ L_{OU}=-\Delta+x\cdot\nabla.
\end{equation}
Write $d\mu=\rho(x)dx$, where $\rho\equiv1$ in the first two cases and $\rho=\rho_\gamma$ in the Ornstein--Uhlenbeck case.  The natural cancellation condition for the transport is
\begin{equation}\label{eq:weighteddiv-exist}
 \nabla\cdot(\rho u)=0.
\end{equation}
For Lebesgue measure this is simply $\nabla\cdot u=0$.

The notion of weak solution used below is the standard distributional formulation of a transport--diffusion equation, adapted here to the reference measure $\mu$ and to the self-adjoint dissipation $g(A)$.  It is obtained by testing the equation against smooth space--time functions, integrating by parts in time, and using \eqref{eq:weighteddiv-exist} to transfer the spatial derivative in the transport term to the test function.  Weak formulations of this type are classical in the quasi-geostrophic and dissipative transport literature, see for example Resnick~\cite{Resnick} and Marchand~\cite{Marchand}.  The functional-analytic viewpoint of de la Llave and Valdinoci~\cite{deLaLlaveValdinoci} is also close in spirit to the present setting, in that the dissipative mechanism is formulated through semigroup properties rather than through a particular Fourier representation.

\begin{definition}
Let $1<p<\infty$, $f_0\in L^p(\mu)$ and let $u$ be a prescribed smooth velocity field, bounded together with its first spatial derivatives on finite time intervals, satisfying \eqref{eq:weighteddiv-exist}.  This regularity assumption is chosen to keep the existence argument focused on the Bernstein dissipation. Note that it can be weakened by the usual approximation procedure.  A function
\[
 f\in L^\infty_{\mathrm{loc}}([0,\infty);L^p(\mu))
\]
is a \emph{global weak solution} of
\begin{equation}\label{eq:PDE}
 \partial_t f+u\cdot\nabla f=-\sigma g(A)f,
 \qquad f(0)=f_0,
\end{equation}
if, for every $\varphi\in C_c^\infty([0,\infty);\mathcal S(\mathbb R^n))$,
\begin{equation}\label{eq:weak}
\begin{aligned}
  &\int_0^\infty\!\!\int_{\mathbb R^n} f\,\partial_t\varphi\,d\mu dt
  +\int_0^\infty\!\!\int_{\mathbb R^n} f\,u\cdot\nabla\varphi\,d\mu dt
  -\sigma\int_0^\infty\!\!\int_{\mathbb R^n} f\,g(A)\varphi\,d\mu dt \\
  &\hspace{35mm}+\int_{\mathbb R^n} f_0\varphi(0)\,d\mu=0.
\end{aligned}
\end{equation}
Since the test functions have compact support in time, the integrals in
\eqref{eq:weak} are always taken over a finite time interval.  Thus the
formulation imposes no global time-integrability condition on $f$.  The last
term in \eqref{eq:weak} is the boundary term at $t=0$ arising from integration
by parts in time.  Hence the initial datum is incorporated directly into the
distributional identity, and no a priori strong trace $f(0)$ in $L^p(\mu)$ is
required by the definition.  In Theorem~\ref{thm:exist} the constructed
solution will in fact belong to $C_w([0,\infty);L^p(\mu))$, where
$C_w([0,\infty);L^p(\mu))$ denotes the space of weakly continuous
$L^p(\mu)$-valued functions. Equivalently,
$f\in C_w([0,\infty);L^p(\mu))$ if
\[
 t\longmapsto \int_{\mathbb R^n} f(t,x)h(x)\,d\mu(x)
\]
is continuous on $[0,\infty)$ for every $h\in L^{p'}(\mu)$.  Thus the
distributional prescription above identifies the weak trace of $f$ at
$t=0$ with $f_0$.

The dissipative term is written with $g(A)$ acting on the test function.  This is natural in the present self-adjoint setting and, more importantly, avoids requiring $g(A)f$ to belong to $L^p(\mu)$ at the level of the definition.  Let $p'=p/(p-1)$.  For the three operators in \eqref{eq:modelpairs}, $\mathcal S(\mathbb R^n)$ is an admissible class of spatial test functions and, for every $\varphi\in\mathcal S(\mathbb R^n)$,
\[
        g(A)\varphi\in L^{p'}(\mu).
\]
Indeed, write $g\sim(a,b,\nu)$.  Since $A\varphi\in\mathcal S(\mathbb R^n)$ for each of the three model operators, both $\varphi$ and $A\varphi$ belong to $L^{p'}(\mu)$.  The Phillips representation and the $L^{p'}$-contractivity of $T(s)$ give
\begin{equation}\label{eq:testPhillips}
 \|(I-T(s))\varphi\|_{L^{p'}(\mu)}
 \le
 \min\!\left\{2\|\varphi\|_{L^{p'}(\mu)},
 s\|A\varphi\|_{L^{p'}(\mu)}\right\}.
\end{equation}
Here the second estimate follows from
$ (I-T(s))\varphi=\int_0^s T(r)A\varphi\,dr$.
Consequently,
\[
\begin{split}
 \|g(A)\varphi\|_{L^{p'}(\mu)}
 &\le a\|\varphi\|_{L^{p'}(\mu)}
      +b\|A\varphi\|_{L^{p'}(\mu)}\\
 &\quad+\int_{(0,\infty)}
 \min\!\left\{2\|\varphi\|_{L^{p'}(\mu)},
 s\|A\varphi\|_{L^{p'}(\mu)}\right\}\,\nu(ds)<\infty,
\end{split}
\]
because $\int_{(0,\infty)}(1\wedge s)\,\nu(ds)<\infty$.  Hence every term in \eqref{eq:weak} is well defined.  Notice that no invariance statement of the form $g(A)\mathcal S\subset\mathcal S$ is needed here. In general such a statement would be unnecessarily strong for non-local Bernstein functions.
\end{definition}

\begin{theorem}[Global weak existence for the model operators]\label{thm:exist}
Let $(\mu,A)$ be one of the three pairs in \eqref{eq:modelpairs}, let
$1<p<\infty$, $\sigma>0$, and let $g$ be an arbitrary Bernstein function.
Assume $f_0\in L^p(\mu)$ and that $u$ satisfies the hypotheses above.  Then
\eqref{eq:PDE} admits a global weak solution
\[
 f\in L^\infty(0,\infty;L^p(\mu))
       \cap C_w([0,\infty);L^p(\mu)).
\]
In particular, the solution satisfies Definition~4.1 directly on the whole
half-line $[0,\infty)$.  Moreover,
\begin{equation}\label{eq:Lpweak}
 \|f(t)\|_{L^p(\mu)}
 \le e^{-\sigma g(0+)t}\|f_0\|_{L^p(\mu)},
 \qquad t\ge0.
\end{equation}
\end{theorem}

\begin{proof}
We give the approximation and limiting argument in detail.  Besides proving
existence, the construction explains why the solution obtained here is genuinely
global even though compactness is used on finite time intervals.

\medskip
\noindent\emph{Step 1: a bounded Bernstein approximation which preserves the
killing term.}
Put
\[
        a:=g(0+),\qquad g_0:=g-a.
\]
Then $g_0$ is a Bernstein function with $g_0(0+)=0$.  For $N\in\mathbb N$
define
\begin{equation*}\label{eq:gN}
        g_N(\lambda)
        :=a+\frac{N g_0(\lambda)}{N+g_0(\lambda)},
        \qquad \lambda\ge0.
\end{equation*}
The function $r\mapsto Nr/(N+r)$ is a bounded Bernstein function vanishing at
zero, and Bernstein functions are stable under composition.  Hence $g_N$ is a
bounded Bernstein function.  Moreover,
\[
        g_N(0+)=a=g(0+),\qquad
        g_N(\lambda)\uparrow g(\lambda)
        \quad(N\to\infty)
\]
for every $\lambda\ge0$.  The preservation of the constant $a$ will be useful
below: every approximate problem has exactly the same exponential $L^p$ factor
as the limiting equation.

In the remainder of this step, let $B:=g_0(A)$ denote the $L^{p'}$ realization of the generator obtained by subordination.  The semigroup generated by $-B$ is contractive on $L^{p'}(\mu)$.  Applying the Bernstein function $r\mapsto Nr/(N+r)$ to $B$ gives
\[
        g_N(A)=aI+N B(N+B)^{-1}
             =aI+N\bigl[I-N(N+B)^{-1}\bigr]
\]
on $L^{p'}(\mu)$.  Thus $g_N(A)$ is bounded there.  The same construction, using the consistent subordinate semigroups, gives bounded consistent realizations on every $L^q(\mu)$, $1<q<\infty$.  More importantly, if
$\varphi\in\mathcal S(\mathbb R^n)$, then the argument following
\eqref{eq:testPhillips} gives $g(A)\varphi\in L^{p'}(\mu)$, hence
$B\varphi=(g(A)-aI)\varphi\in L^{p'}(\mu)$.  Therefore
\begin{equation}\label{eq:gNtestconv}
\begin{split}
 \|g_N(A)\varphi-g(A)\varphi\|_{p'}
 &=\|[N(N+B)^{-1}-I]B\varphi\|_{p'}\\
 &\longrightarrow0,
 \qquad N\to\infty,
\end{split}
\end{equation}
because $N(N+B)^{-1}\to I$ strongly on $L^{p'}(\mu)$.  The latter is the
standard resolvent approximation of the identity for the generator $B$ of a
contraction semigroup.  Thus the convergence needed below takes place in the
precise space dual to $L^p$, and no invariance assertion such as
$g(A)\mathcal S\subset\mathcal S$ is used.

\medskip
\noindent\emph{Step 2: construction of the bounded-dissipation approximants.}
We now construct the approximate solutions rather than appealing to a
parabolic existence theorem.  This also shows that the artificial viscosity
term is not needed.  Choose $N_k\uparrow\infty$, put $g_k:=g_{N_k}$, and
consider
\begin{equation}\label{eq:regmodel}
 \partial_t f_k+u\cdot\nabla f_k=-\sigma g_k(A)f_k,
 \qquad f_k(0)=f_0.
\end{equation}
Since $g_k$ is bounded, $g_k(A)$ is a bounded operator on $L^p(\mu)$.  We
construct the transport part first.

For $s,t\ge0$ and $x\in\mathbb R^n$, let $X(t;s,x)$ be the flow generated by
$u$,
\begin{equation}\label{eq:flow-u}
 \frac{d}{dt}X(t;s,x)=u(t,X(t;s,x)),\qquad X(s;s,x)=x.
\end{equation}
On every finite time interval, $u$ is bounded and globally Lipschitz in the
spatial variable, because $u$ and $\nabla u$ are bounded there.  Hence
\eqref{eq:flow-u} has a unique global flow on that interval, and
$x\mapsto X(t;s,x)$ is a $C^1$-diffeomorphism with inverse
$x\mapsto X(s;t,x)$.  The weighted incompressibility condition implies that
this flow preserves the measure $\mu$.  Indeed, if
$J(t;s,x):=\det D_xX(t;s,x)$, Liouville's formula gives
\[
 \frac{d}{dt}J(t;s,x)
 =\big(\nabla\cdot u\big)(t,X(t;s,x))J(t;s,x).
\]
At the same time,
\[
 \frac{d}{dt}\rho(X(t;s,x))
 =\nabla\rho(X(t;s,x))\cdot u(t,X(t;s,x)).
\]
Consequently
\[
 \frac{d}{dt}\big[\rho(X(t;s,x))J(t;s,x)\big]
 =\big[\nabla\cdot(\rho u)\big](t,X(t;s,x))J(t;s,x)=0,
\]
and therefore
\begin{equation}\label{eq:measure-flow}
 \rho(X(t;s,x))J(t;s,x)=\rho(x).
\end{equation}
Here $\rho\equiv1$ for the Laplacian and Hermite cases, whereas
$\rho=\rho_\gamma$ in the Ornstein--Uhlenbeck case.  Thus the transport
evolution
\begin{equation}\label{eq:transport-evolution}
 (U(t,s)h)(x):=h(X(s;t,x))
\end{equation}
defines an isometry on $L^q(\mu)$ for every $1\le q\le\infty$:
\begin{equation}\label{eq:U-isometry}
 \|U(t,s)h\|_{L^q(\mu)}=\|h\|_{L^q(\mu)}.
\end{equation}
Moreover, $U(t,r)U(r,s)=U(t,s)$ and $U(s,t)=U(t,s)^{-1}$.  We shall also use the strong continuity of this evolution on $L^q(\mu)$ for $1\le q<\infty$.  For $h\in C_c^\infty(\mathbb R^n)$, the continuity of the flow and the fact that, on compact time intervals, $X(s;t,\cdot)$ maps compact sets into bounded sets imply
\[
        \|U(t,s)h-h\|_{L^q(\mu)}\longrightarrow0
        \qquad (t\to s)
\]
by dominated convergence.  Since $C_c^\infty(\mathbb R^n)$ is dense in $L^q(\mu)$ and $U(t,s)$ is an isometry, the same conclusion holds for every $h\in L^q(\mu)$.  The same density argument, together with the continuous dependence of the flow on both time variables, gives joint strong continuity of $(t,s)\mapsto U(t,s)h$ on compact subsets of $[0,\infty)^2$.

We seek $f_k$ in mild form,
\begin{equation}\label{eq:mild-k}
 f_k(t)=U(t,0)f_0
 -\sigma\int_0^t U(t,s)g_k(A)f_k(s)\,ds.
\end{equation}
Fix $T>0$ and set $E_T=C([0,T];L^p(\mu))$.  Starting from
$f_k^{(0)}(t)=U(t,0)f_0$, define the Picard iterates
\[
 f_k^{(m+1)}(t)=U(t,0)f_0
 -\sigma\int_0^tU(t,s)g_k(A)f_k^{(m)}(s)\,ds.
\]
If $M_k:=\|g_k(A)\|_{L^p\to L^p}$, then \eqref{eq:U-isometry} gives, by
induction,
\[
 \sup_{0\le t\le T}
 \|f_k^{(m+1)}(t)-f_k^{(m)}(t)\|_p
 \le \frac{(\sigma M_kT)^m}{m!}
 \sup_{0\le t\le T}\|f_k^{(1)}(t)-f_k^{(0)}(t)\|_p.
\]
Hence the Picard sequence converges in $E_T$ to a solution of
\eqref{eq:mild-k}.  The same estimate applied to the difference of two
solutions proves uniqueness.  Since $T>0$ is arbitrary and uniqueness makes
the solutions obtained on overlapping intervals agree, \eqref{eq:mild-k}
defines a unique
\[
        f_k\in C([0,\infty);L^p(\mu)).
\]
Thus the approximate solutions have been constructed globally using only the
transport flow and the boundedness of $g_k(A)$.

For completeness, we also derive the weak equation and the $L^p$ estimate
directly from this construction.  Put
\[
        h_k(t):=U(0,t)f_k(t).
\]
Using the evolution property in \eqref{eq:mild-k}, we obtain
\begin{equation}\label{eq:interaction-k}
 h_k(t)=f_0-\sigma\int_0^t C_k(s)h_k(s)\,ds,
 \qquad
 C_k(s):=U(0,s)g_k(A)U(s,0).
\end{equation}
For each fixed $v\in L^p(\mu)$, the map $s\mapsto C_k(s)v$ is continuous in $L^p(\mu)$.  Indeed, this follows from the strong continuity of $U(0,s)$ and $U(s,0)$ proved above and the boundedness of $g_k(A)$.  Moreover,
\[
        \|C_k(s)\|_{L^p\to L^p}
        \le \|g_k(A)\|_{L^p\to L^p}.
\]
Since $h_k\in C([0,\infty);L^p(\mu))$, it follows that $s\mapsto C_k(s)h_k(s)$ is continuous in $L^p(\mu)$.  Consequently, \eqref{eq:interaction-k} yields the stronger conclusion
$h_k\in C^1([0,\infty);L^p(\mu))$ and
\begin{equation*}
 h_k'(t)=-\sigma C_k(t)h_k(t)
 \qquad\hbox{for every }t\ge0.
\end{equation*}
Since $1<p<\infty$, the map $v\mapsto\|v\|_p^p$ is continuously
Fr\'echet differentiable on $L^p(\mu)$.  Hence, for a.e. $t$,
\[
 \frac{d}{dt}\|h_k(t)\|_p^p
 =-\sigma p\,
 \langle C_k(t)h_k(t),|h_k(t)|^{p-2}h_k(t)\rangle_{p,p'}.
\]
The operators $U(t,s)$ are composition isometries.  If
$f_k(t)=U(t,0)h_k(t)$, the change of variables \eqref{eq:measure-flow} yields
\[
 \langle C_k(t)h_k(t),|h_k(t)|^{p-2}h_k(t)\rangle_{p,p'}
 =\langle g_k(A)f_k(t),|f_k(t)|^{p-2}f_k(t)\rangle_{p,p'}.
\]
We record explicitly why the dissipativity estimate is available for every $v\in L^p(\mu)$, rather than only on $D(A)$.  Since $g_k$ is a bounded Bernstein function, its L\'evy--Khintchine representation has zero drift and a finite L\'evy measure: $g_k\sim(a,0,\nu_k)$ with $\nu_k((0,\infty))<\infty$.  Hence Phillips' formula defines a Bochner integral on all of $L^p(\mu)$,
\[
        g_k(A)v=av+\int_{(0,\infty)}(I-T(r))v\,\nu_k(dr).
\]
Lemma~\ref{lem:kernel}, followed by integration with respect to $\nu_k$, therefore gives
\[
 \langle g_k(A)v,|v|^{p-2}v\rangle_{p,p'}
 \ge a\|v\|_p^p,
 \qquad v\in L^p(\mu).
\]
Thus no domain approximation is hidden at this point.  Since
$U(t,0)$ is an isometry, $\|h_k(t)\|_p=\|f_k(t)\|_p$, and therefore
\[
 \frac{d}{dt}\|f_k(t)\|_p^p
 \le-\sigma pa\|f_k(t)\|_p^p
 \qquad\hbox{for a.e. }t>0.
\]
Gronwall's inequality gives the uniform estimate
\begin{equation}\label{eq:approxLp}
 \|f_k(t)\|_p
 \le e^{-\sigma at}\|f_0\|_p,
 \qquad t\ge0.
\end{equation}

Finally, \eqref{eq:mild-k} is the variation-of-constants formula for the
transport equation with the $L^p$ forcing
$-\sigma g_k(A)f_k\in C([0,T];L^p(\mu))$.  Equivalently, using
\eqref{eq:transport-evolution}, differentiating against a smooth compactly
supported test function along the characteristics and then integrating in
$x$ with \eqref{eq:measure-flow}, one obtains, for every
$\varphi\in C_c^\infty([0,T);\mathcal S(\mathbb R^n))$,
\begin{equation}\label{eq:weak-k}
 \int_0^T\!\!\int_{\mathbb R^n}f_k\,\partial_t\varphi\,d\mu dt
 +\int_0^T\!\!\int_{\mathbb R^n}f_k\,u\cdot\nabla\varphi\,d\mu dt
 -\sigma\int_0^T\!\!\int_{\mathbb R^n}f_k\,g_k(A)\varphi\,d\mu dt
 +\int_{\mathbb R^n}f_0\varphi(0)\,d\mu=0.
\end{equation}
Let us make the duality used in the dissipative term explicit.  The semigroup $T(r)$ is symmetric on $L^2(\mu)$ and its $L^p$ and $L^{p'}$ realizations are consistent.  Therefore, for $v\in L^p(\mu)$ and $w\in L^{p'}(\mu)$,
\[
        \langle (I-T(r))v,w\rangle_{p,p'}
        =\langle v,(I-T(r))w\rangle_{p,p'}.
\]
Since the L\'evy measure of the bounded Bernstein function $g_k$ is finite, we may integrate this identity in Phillips' formula and obtain
\[
        \langle g_k(A)v,w\rangle_{p,p'}
        =\langle v,g_k(A)w\rangle_{p,p'}.
\]
This is precisely the identity used in passing from the forcing term in \eqref{eq:regmodel} to the third term of \eqref{eq:weak-k}.  Thus both the approximate equation and its a priori estimate have been obtained without invoking any external parabolic existence theorem.

\medskip
\noindent\emph{Step 3: compactness on every finite time interval and a single
global limit.}
Fix first an integer $m\ge1$.  Since $1<p<\infty$, both $L^p(\mu)$ and $L^{p'}(\mu)$ are separable and
reflexive.  Hence $L^1(0,m;L^{p'}(\mu))$ is separable and
$L^\infty(0,m;L^p(\mu))$ is its dual in the usual Bochner sense.  By
Banach--Alaoglu, together with metrizability of bounded weak-* sets for a
separable predual, the uniform estimate \eqref{eq:approxLp} therefore gives
sequential weak-* compactness.  Thus a subsequence converges weak-* on $(0,1)$.
From that subsequence choose a further subsequence converging weak-* on $(0,2)$,
and continue inductively.  Taking the diagonal subsequence, still denoted by
$(f_k)$, we obtain a single function
\[
        f\in L^\infty_{\rm loc}([0,\infty);L^p(\mu))
\]
such that, for every integer $m\ge1$,
\begin{equation}\label{eq:weakstar-global}
        f_k\stackrel{*}{\rightharpoonup}f
        \quad\hbox{in }L^\infty(0,m;L^p(\mu)).
\end{equation}
The diagonal construction is the point which turns the finite-interval
compactness argument into one global solution; no uniqueness of weak solutions
is required.

\medskip
\noindent\emph{Step 4: passage to the weak equation.}
Let $T>0$ and
$\varphi\in C_c^\infty([0,T);\mathcal S(\mathbb R^n))$.  Choose an integer
$m>T$.  The approximate weak identity \eqref{eq:weak-k} has already been obtained in
Step~2.  We pass to the limit in that identity term by term.  Since
$\partial_t\varphi\in L^1(0,T;L^{p'}(\mu))$, \eqref{eq:weakstar-global}
implies convergence of the first term.  The assumptions on $u$ and the
Schwartz regularity of $\varphi$ give
$u\cdot\nabla\varphi\in L^1(0,T;L^{p'}(\mu))$, so the transport term converges
in the same way.

For the Bernstein term, write
\[
\begin{split}
 &\int_0^T\!\!\int_{\mathbb R^n}
 f_k\,g_k(A)\varphi\,d\mu dt
 -\int_0^T\!\!\int_{\mathbb R^n}
 f\,g(A)\varphi\,d\mu dt\\
 &=\int_0^T\!\!\int_{\mathbb R^n}
 f_k\,[g_k(A)-g(A)]\varphi\,d\mu dt
 +\int_0^T\!\!\int_{\mathbb R^n}
 (f_k-f)\,g(A)\varphi\,d\mu dt.
\end{split}
\]
The second term tends to zero by weak-* convergence because
$g(A)\varphi\in L^1(0,T;L^{p'}(\mu))$.  For the first one, H\"older's
inequality, \eqref{eq:approxLp}, and \eqref{eq:gNtestconv}, applied uniformly
to the compact time support of $\varphi$, give convergence to zero.  More
explicitly, if $K\Subset[0,T)$ contains the time support of $\varphi$, then
\[
 \left|\int_K\!\!\int_{\mathbb R^n}
 f_k[g_k(A)-g(A)]\varphi\,d\mu dt\right|
 \le C_T\int_K
 \|[g_k(A)-g(A)]\varphi(t)\|_{p'}\,dt\longrightarrow0.
\]
To justify the last convergence uniformly in time, set
$R_k:=N_k(N_k+B)^{-1}$.  The contraction-semigroup resolvent estimate gives
$\|R_k\|_{L^{p'}\to L^{p'}}\le1$, while $R_k\to I$ strongly on
$L^{p'}(\mu)$.  Moreover,
$B\varphi(t)=g_0(A)\varphi(t)$ depends continuously on $t$ in $L^{p'}(\mu)$:
this follows from the estimate used after \eqref{eq:testPhillips}, applied to
differences of Schwartz functions.  Hence
$\{B\varphi(t):t\in K\}$ is compact in $L^{p'}(\mu)$.  A uniformly bounded
sequence of operators converging strongly to the identity converges uniformly
on compact subsets, and therefore
\[
 \sup_{t\in K}\|[g_k(A)-g(A)]\varphi(t)\|_{p'}
 =\sup_{t\in K}\|(R_k-I)B\varphi(t)\|_{p'}\longrightarrow0.
\]
This proves the required convergence without any appeal to an invariant core.

The initial term is independent of $k$.  Passing
to the limit in \eqref{eq:weak-k} proves \eqref{eq:weak} on $[0,T]$.  Since
$T>0$ was arbitrary and the same diagonal limit $f$ is used for every $T$,
$f$ is a global weak solution in the sense stated in the theorem.

\medskip
\noindent\emph{Step 5: weak continuity and identification of the initial
trace.}
We next show that the global solution has the claimed time continuity.  Fix
$T>0$ and $\psi\in\mathcal S(\mathbb R^n)$.  Taking test functions of the form
$\varphi(t,x)=\eta(t)\psi(x)$ in \eqref{eq:weak}, with
$\eta\in C_c^\infty([0,T))$, shows in the sense of distributions on $(0,T)$
that
\[
 \frac{d}{dt}\int_{\mathbb R^n}f(t,x)\psi(x)\,d\mu(x)
 =\int_{\mathbb R^n}f(t,x)u(t,x)\cdot\nabla\psi(x)\,d\mu(x)
  -\sigma\int_{\mathbb R^n}f(t,x)g(A)\psi(x)\,d\mu(x).
\]
The right-hand side belongs to $L^1(0,T)$: this follows from the local
$L^\infty_tL^p_\mu$ bound, the assumptions on $u$, and
$g(A)\psi\in L^{p'}(\mu)$.  Hence
\[
        t\longmapsto\int_{\mathbb R^n}f(t)\psi\,d\mu
\]
has an absolutely continuous representative on $[0,T]$.  Returning to the
boundary term in \eqref{eq:weak} identifies its value at $t=0$ with
$\int f_0\psi\,d\mu$.

Since $\mathcal S(\mathbb R^n)$ is dense in $L^{p'}(\mu)$ for each of the three
reference measures, and $f$ is uniformly bounded in $L^p(\mu)$ on $[0,T]$,
the preceding continuity extends by approximation from
$\psi\in\mathcal S$ to every $h\in L^{p'}(\mu)$.  Thus
\[
        f\in C_w([0,T];L^p(\mu)),\qquad f(0)=f_0
        \quad\hbox{weakly in }L^p(\mu).
\]
Because $T$ is arbitrary and the representatives agree on overlapping
intervals, this yields
\[
        f\in C_w([0,\infty);L^p(\mu)).
\]

\medskip
\noindent\emph{Step 6: the global estimate.}
It remains to pass the pointwise estimate \eqref{eq:approxLp} to the weak-* limit without assuming pointwise convergence of the approximating sequence.  Fix $T>0$ and define
\[
        F_k(t):=e^{\sigma at}f_k(t),
        \qquad
        F(t):=e^{\sigma at}f(t),
        \qquad 0<t<T.
\]
By \eqref{eq:approxLp},
\[
        \|F_k\|_{L^\infty(0,T;L^p(\mu))}
        \le \|f_0\|_p
        \qquad\hbox{for every }k.
\]
Multiplication by the bounded scalar function $e^{\sigma at}$ preserves weak-* convergence on $(0,T)$; hence \eqref{eq:weakstar-global} gives
\[
        F_k\stackrel{*}{\rightharpoonup}F
        \quad\hbox{in }L^\infty(0,T;L^p(\mu)).
\]
The closed ball of radius $\|f_0\|_p$ in this dual space is weak-* closed.  Therefore
\[
        \|F\|_{L^\infty(0,T;L^p(\mu))}
        \le \|f_0\|_p.
\]
Equivalently,
\begin{equation}\label{eq:Lp-ae-limit}
        \|f(t)\|_p
        \le e^{-\sigma at}\|f_0\|_p
        \qquad\hbox{for a.e. }t\in(0,T).
\end{equation}
Notice that this argument uses only weak-* convergence in space-time (no pointwise convergence of $f_k(t)$ is being assumed).

We now use the weakly continuous representative obtained in Step~5 to remove the exceptional set.  Given $t\in[0,T]$, choose $t_j\to t$ such that \eqref{eq:Lp-ae-limit} holds at every $t_j$.  Then
$f(t_j)\rightharpoonup f(t)$ in $L^p(\mu)$, and weak lower semicontinuity of the norm yields
\[
 \|f(t)\|_p
 \le\liminf_{j\to\infty}\|f(t_j)\|_p
 \le\lim_{j\to\infty}e^{-\sigma a t_j}\|f_0\|_p
 =e^{-\sigma at}\|f_0\|_p.
\]
Thus the estimate holds for every $t\in[0,T]$.  Since $T>0$ is arbitrary and $a=g(0+)\ge0$, we obtain
\[
        \|f(t)\|_p\le e^{-\sigma g(0+)t}\|f_0\|_p,
        \qquad t\ge0,
\]
and in particular
\[
        \sup_{t\ge0}\|f(t)\|_p\le\|f_0\|_p.
\]
Hence $f\in L^\infty(0,\infty;L^p(\mu))$.  This proves
\eqref{eq:Lpweak} and completes the proof.
\end{proof}

\begin{remark}
The theorem is deliberately stated for the three concrete operators rather than for an arbitrary self-adjoint $A$.  The abstract dissipativity needs only a Dirichlet form, but existence for $u\cdot\nabla+g(A)$ also needs a common test class, a well-defined transport flow and compatibility of that flow with the reference measure.  Conditions of exactly this type would give an abstract extension, but writing them out would obscure the three examples for which they are automatic.
\end{remark}

\begin{remark}[Uniqueness and a stronger mild regime]
Theorem~\ref{thm:exist} is an existence result in the weak class of Definition~4.1, and we do not address uniqueness in that class.  This is deliberate: the approximation argument above is designed to retain the $L^p$ dissipative estimate under the minimal assumption that $g$ is an arbitrary Bernstein function, without imposing the additional short-time regularization that is typically used in a stronger evolution theory.  This distinction is also consistent with the viewpoint of de la Llave and Valdinoci~\cite{deLaLlaveValdinoci}: for a prescribed divergence-free velocity they develop the functional-analytic $L^p$ estimates for fractional dissipation and, in the regime with sufficient smoothing, use a stronger Duhamel construction.  Under additional regularity assumptions of this kind one may expect a corresponding uniqueness theory, but we do not pursue it here.

No lower growth condition on $g$ at infinity is used in Theorem~\ref{thm:exist}.  Hence the weak existence result includes, for each of the three base operators,
\[
 g(\lambda)=\lambda^\alpha,\qquad
 g(\lambda)=\log(1+\lambda),\qquad
 g(\lambda)=\frac{\lambda}{1+\lambda}.
\]
The bounded example is particularly useful for locating the scope of the theorem: since $g(\lambda)\to1$ as $\lambda\to\infty$, its semigroup has no positive-order high-frequency smoothing to exploit.  Thus the weak existence statement genuinely reaches beyond the class for which uniqueness or a stronger mild theory could be obtained simply by recovering a spatial derivative from the dissipative semigroup.

For some Bernstein functions one may ask for a stronger construction, of mild type, by adapting the Duhamel strategy used by de la Llave and Valdinoci~\cite{deLaLlaveValdinoci}.  Such an argument requires additional short-time smoothing and is therefore genuinely more restrictive than the weak theory proved above.  In the Laplacian case, writing
\[
        S_t^g=e^{-t g(-\Delta)},
\]
a natural sufficient requirement for a perturbation which loses one spatial derivative is
\begin{equation*}
        \int_0^T
        \|\nabla S_t^g\|_{L^p(\mathbb R^n)\to L^p(\mathbb R^n)}\,dt<\infty.
\end{equation*}
Indeed, Bochner subordination and the heat-semigroup gradient estimate lead formally to
\[
 \|\nabla S_t^g f\|_p
 \le C_p M_g(t)\|f\|_p,
 \qquad
 M_g(t)=\frac1{\sqrt\pi}\int_0^\infty
        \lambda^{-1/2}e^{-t g(\lambda)}\,d\lambda,
\]
whenever the last integral is finite.  Thus the integrability of $M_g$ near the origin is the condition which allows the Duhamel term to recover one derivative.

For the fractional symbol $g(\lambda)=\lambda^\alpha$ one has
\[
        M_g(t)\asymp t^{-1/(2\alpha)},
\]
so this mechanism applies when $\alpha>1/2$, recovering the familiar threshold.  The same high-frequency behavior occurs for the relativistic Bernstein function
\[
        g(\lambda)=(m+\lambda)^\alpha-m^\alpha,
\]
and hence the same condition $\alpha>1/2$ is expected in this perturbative regime.  In contrast, for
$g(\lambda)=\log(1+\lambda)$,
\[
 M_g(t)=\frac1{\sqrt\pi}\int_0^\infty
 \lambda^{-1/2}(1+\lambda)^{-t}\,d\lambda,
\]
which is finite only for $t>1/2$ and therefore is not integrable at the initial time in the sense required above.  If $g$ is bounded at infinity, as for
$g(\lambda)=\lambda/(1+\lambda)$, the subordinated semigroup cannot provide a uniform one-derivative high-frequency gain of this kind.

For the Hermite and Ornstein--Uhlenbeck operators an analogous mild theory can in principle be developed from suitable short-time gradient estimates for their semigroups and their subordinations.  We do not pursue that stronger theory here.  The point of Theorem~\ref{thm:exist} is precisely that global weak $L^p$ solvability requires none of these additional smoothing assumptions and remains valid for an arbitrary Bernstein function.
\end{remark}

\section{$L^p$ maximum principles and quantitative decay}
We return to the abstract symmetric submarkovian setting of Section 2, but now assume that $X=\R^n$ and that $d\mu(x)=\rho(x)\,dx$, where $\rho>0$ is locally integrable. The scalar product in $L^2(\mu)$ is therefore $\langle h,k\rangle_2=\int_{\R^n}h(x)k(x)\rho(x)\,dx$. Let $u:\R^n\times(0,T)\to\R^n$ be sufficiently regular and assume
\begin{equation}\label{eq:weighted}
 \nabla\cdot(\rho u)=0.
\end{equation}
Consider a sufficiently regular solution of
\[
 \partial_t f+u\cdot\nabla f=-\sigma g(A)f.
\]
The weighted divergence-free condition is exactly the condition needed to remove the transport contribution from the $L^p(\mu)$ energy. Indeed,
\[
 \int_{\R^n}(u\cdot\nabla f)|f|^{p-2}f\,d\mu
 =\frac1p\int_{\R^n}u\cdot\nabla(|f|^p)\rho\,dx
 =-\frac1p\int_{\R^n}|f|^p\nabla\cdot(\rho u)\,dx=0.
\]
Consequently
\begin{equation}\label{eq:deriv}
 \frac d{dt}\|f(t)\|_{L^p(\mu)}^p
 =-\sigma p\,\ip{g(A)f}{|f|^{p-2}f}.
\end{equation}

\begin{theorem}[$L^p$ maximum principle]\label{thm:max}
For $1<p<\infty$,
\[
 \|f(t)\|_{L^p(\mu)}\le
 e^{-\sigma g(0+)t}\|f(0)\|_{L^p(\mu)}.
\]
\end{theorem}
\begin{proof}
Combine \eqref{eq:deriv} with Theorem \ref{thm:SV}.
\end{proof}

\begin{theorem}[Dyadic quantitative dissipation]\label{thm:decay}
Let $p=2^j$, $j\ge1$, and assume that the subordinated form satisfies \eqref{eq:Nash}. If
$f(t)\in L^{p/2}(\mu)\cap L^p(\mu)$ is sufficiently regular and \eqref{eq:weighted} holds, then
\begin{equation}\label{eq:decay}
\begin{aligned}
  \frac d{dt}\|f(t)\|_p^p
  &\le-\sigma p a\|f(t)\|_p^p \\
  &\quad-\frac{4\sigma(p-1)}p\,\|f(t)\|_p^p
  D_{g_0,\beta}\!\left(
  \frac{\|f(t)\|_p^p}{\|f(t)\|_{p/2}^p}\right).
\end{aligned}
\end{equation}
\end{theorem}
\begin{proof}
From \eqref{eq:deriv} and Theorem \ref{thm:SV},
\[
 \frac d{dt}\|f\|_p^p\le-\sigma pa\|f\|_p^p
 -\frac{4\sigma(p-1)}p\E_{g,0}(|f|^{p/2},|f|^{p/2}).
\]
Apply \eqref{eq:Nash} to $h=|f|^{p/2}$ and use
$\|h\|_2^2=\|f\|_p^p$ and $\|h\|_1^2=\|f\|_{p/2}^p$.
\end{proof}

\begin{remark}[The pointwise route to the dyadic estimates]\label{rem:pointwise-dyadic}
Theorems~\ref{thm:max} and \ref{thm:decay} were proved using the
Stroock--Varopoulos inequality because that argument is abstract and applies
directly throughout the full range $1<p<\infty$.  For the three model
operators of Example~2.1, however, the pointwise method of Section~3.1 gives
an alternative route.  Indeed, apply Proposition~\ref{prop:pointwise} to
$g_0=g-a$, for which $g_0(0+)=0$.  If $p=2^j$, repeated application of
\eqref{eq:pointwiseBernstein}, first to $f$ and then to the successive even
powers of $f$, gives
\begin{equation*}
 \int_X |f|^{p-2}f\,g_0(A)f\,d\mu
 \ge \frac{2}{p}
 \int_X |f|^{p/2}g_0(A)(|f|^{p/2})\,d\mu.
\end{equation*}
Consequently,
\[
 \int_X |f|^{p-2}f\,g(A)f\,d\mu
 \ge a\|f\|_p^p+\frac{2}{p}
 \mathcal E_{g,0}(|f|^{p/2},|f|^{p/2}).
\]
Combining this inequality with the subordinated Nash inequality
\eqref{eq:Nash} yields the same maximum-principle mechanism and a dyadic
quantitative decay estimate of the same form as Theorem~\ref{thm:decay},
although with the constant furnished by the pointwise iteration rather than
the sharper Stroock--Varopoulos constant.  Thus Sections~3.1 and~3.2 provide
two genuinely different routes to the estimates used here: the first is
pointwise and particularly transparent on the dyadic scale, while the second
is the more flexible abstract form argument.
\end{remark}

The preceding differential inequality is the convenient form in which the Nash mechanism can be iterated along the dyadic scale. It is not a restriction of the final decay result to $p\ge2$. The interpolation step used in \cite{AbadiasMiana} only requires decay estimates at consecutive dyadic exponents together with the $L^1$ maximum principle.

\begin{theorem}[Quantitative decay for every $1<p<\infty$]\label{thm:allp}
Assume that for each dyadic exponent $q=2^j$, $j\ge0$, the solution satisfies an estimate
\begin{equation}\label{eq:Mq}
 \|f(t)\|_q\le M_q(t)\|f(0)\|_q,
 \qquad t\ge0,
\end{equation}
where $M_q(t)$ is obtained from the differential inequality \eqref{eq:decay} (with $M_1(t)=e^{-\sigma at}$ from the $L^1$ maximum principle). Then for every $1<p<\infty$ one has quantitative $L^p$ decay.
More precisely, choose consecutive dyadic exponents $q_0< p<q_1=2q_0$, allowing $q_0=1$, and let $0<\theta<1$ be determined by
\[
 \frac1p=\frac{1-\theta}{q_0}+\frac{\theta}{q_1}.
\]
If $f(0)\in L^{q_0}(\mu)\cap L^{q_1}(\mu)$, then
\begin{equation}\label{eq:interpdecay}
 \|f(t)\|_p
 \le M_{q_0}(t)^{1-\theta}M_{q_1}(t)^\theta
 \|f(0)\|_{q_0}^{1-\theta}\|f(0)\|_{q_1}^{\theta}.
\end{equation}
In particular, every decay rate available on the dyadic scale yields, by interpolation, a decay rate for all $1<p<\infty$.
\end{theorem}
\begin{proof}
For each fixed $t$, the interpolation inequality gives
\[
 \|f(t)\|_p\le \|f(t)\|_{q_0}^{1-\theta}\|f(t)\|_{q_1}^{\theta}.
\]
Insert \eqref{eq:Mq} at the two endpoint exponents. This proves \eqref{eq:interpdecay}. For $1<p<2$, take $(q_0,q_1)=(1,2)$; for $p>2$, take the unique $j\ge1$ such that $2^j\le p\le2^{j+1}$. This is exactly the interpolation step used for fractional powers in \cite{AbadiasMiana}, now combined with the Bernstein-subordinated Nash inequalities of \cite{GentilMaheux,SchillingWang}.
\end{proof}

\begin{remark}\label{rem:directallp}
The Stroock--Varopoulos inequality itself holds for every $1<p<\infty$. If, for a particular solution, $|f|^{p/2}\in L^1\cap L^2$ also when $1<p<2$, then the Nash argument may be applied directly and \eqref{eq:decay} remains meaningful after writing its denominator as
\[
 \left(\int_X |f|^{p/2}\,d\mu\right)^2
\]
instead of using the notation $\|f\|_{p/2}^p$. The interpolation formulation of Theorem \ref{thm:allp} is preferable on general infinite measure spaces because it requires no quasi-Banach $L^{p/2}$ assumption.
\end{remark}

\section{Applications: three base operators and explicit Bernstein profiles}
We now organize the examples by the base operator $A$.  For each operator we first record its Nash/super-Poincar\'e function and then apply three representative Bernstein functions.  This organization emphasizes that the geometry of $A$ fixes the basic function $D$, while $g$ changes it through subordination.

\subsection{The Laplacian on $\mathbb R^n$}
Let $A=-\Delta$ on $L^2(\R^n,dx)$.  The classical Nash inequality \cite{Coulhon, Nash} gives
\begin{equation*}\label{eq:Dlap}
 D_\Delta(x)=c_nx^{2/n},\qquad x>0,
\end{equation*}
or, equivalently, the super-Poincar\'e rate $\beta_\Delta(r)=C_nr^{-n/2}$; see also \cite[Section~4.1]{GentilMaheux} for this formulation and its use under subordination.  Formula \eqref{eq:D}, for the examples with $g(0+)=0$ considered below, gives the admissible subordinated profile
\[
 D_{g,\Delta}(x)=\sup_{\lambda>0}g(\lambda)
 \left(1-C_n\frac{\lambda^{n/2}}{x}\right)_+,
\]
while \eqref{eq:gcomposeD} gives
\begin{equation}\label{eq:Dlapg}
 D_{g,\Delta}(x)\asymp g(c_nx^{2/n})
\end{equation}
for the standard examples below.

\paragraph{(i) Fractional powers.} If $g(\lambda)=\lambda^\alpha$, $0<\alpha\le1$, then
\[
 D_{g,\Delta}(x)\asymp x^{2\alpha/n}.
\]
The dyadic Nash iteration and interpolation yield
\begin{equation*}\label{eq:lap-frac-decay}
 \|f(t)\|_p\le C t^{-\frac{n}{2\alpha}(1-1/p)}\|f_0\|_1,
 \qquad 1<p<\infty.
\end{equation*}
This is the homogeneous model: the same power governs both short and long times.

\paragraph{(ii) Logarithmic subordination.} For $g(\lambda)=\log(1+\lambda)$,
\begin{equation*}\label{eq:Dlaplog}
 D_{g,\Delta}(x)\asymp \log(1+c_nx^{2/n}).
\end{equation*}
For $p=2$, $Y=\|f\|_2^2$ and $M=\|f_0\|_1$ satisfy
\[
 Y'\le-c\sigma Y\log\!\left(1+c_n(Y/M^2)^{2/n}\right).
\]
Once $Y/M^2\le1$, the logarithm is comparable to its argument and the heat exponent follows.  Thus for $f_0\in L^1\cap L^p$ there is a finite entrance time $t_*$, depending on the initial $L^p/L^1$ ratio, such that
\begin{equation}\label{eq:lap-log-decay}
 \|f(t)\|_p\le C(t-t_*+1)^{-\frac n2(1-1/p)}\|f_0\|_1,
 \qquad t\ge t_*.
\end{equation}
There is no uniform fixed-time $L^1\to L^p$ smoothing statement for arbitrary $p$, since $e^{-t\log(I-\Delta)}=(I-\Delta)^{-t}$ has only finite-order smoothing.  Related logarithmic equations have also been studied from different viewpoints: Chen--V\'eron \cite{ChenVeron} treat the Cauchy problem for the logarithmic Laplacian without transport, while Chen--Vougalter \cite{ChenVougalter} consider one-dimensional stationary logarithmic equations with drift by Fredholm methods.  These works concern the logarithmic Laplacian $\log(-\Delta)$ (up to normalization), rather than the non-negative operator $\log(I-\Delta)$ considered here. They emphasize the distinct analytic character of logarithmic diffusion, whereas the present argument concerns evolutionary weak $L^p$ solutions with transport.

\paragraph{(iii) Bounded subordination.} If $g(\lambda)=\lambda/(1+\lambda)$, then
\begin{equation*}\label{eq:Dlapbounded}
 D_{g,\Delta}(x)\asymp \frac{c_nx^{2/n}}{1+c_nx^{2/n}}.
\end{equation*}
The profile is linear in $x^{2/n}$ near the origin but saturates at high Nash ratio.  Consequently the long-time decay, after a norm-dependent entrance time, has the heat exponent as in \eqref{eq:lap-log-decay}; however no high-frequency smoothing can be inferred.  This is the clearest example separating long-time decay from short-time regularization.

\begin{figure}[t]
\centering
\includegraphics[width=.78\textwidth]{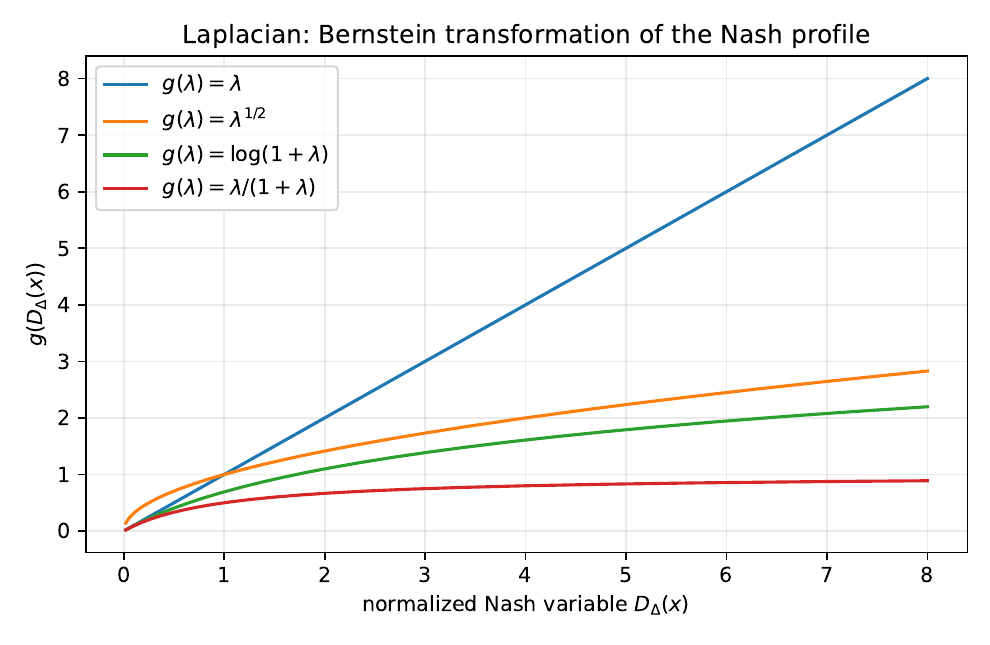}
\caption{Normalized comparison of the Bernstein transformation of the Laplacian Nash profile. The figure displays the different growth regimes rather than a pointwise ordering of the profiles. Constants in \eqref{eq:Dlapg} are normalized to one and $\alpha=1/2$ in the fractional case.}
\label{fig:lap-profiles}
\end{figure}

Figure~\ref{fig:lap-profiles} makes visible the different high-Nash-ratio regimes predicted by the preceding formulas. The comparison should be understood asymptotically rather than as a pointwise ordering: for instance, $x^{1/2}>x$ when $0<x<1$. At large values of the Nash variable, ordinary diffusion has power growth of order one in $D_\Delta$, fractional powers produce the slower algebraic growth $D_\Delta^\alpha$, logarithmic subordination grows only logarithmically, and bounded subordination saturates. Thus the growth of $g$ at high frequencies is directly reflected in the growth of the subordinated Nash profile. The bounded example also illustrates why quantitative long-time dissipation and short-time smoothing must be distinguished.

\subsection{The Hermite operator}
Let $H=-\Delta+|x|^2$ on $L^2(\R^n,dx)$.  The ultracontractivity properties of Schrödinger semigroups, and in particular those associated with the harmonic oscillator, are classical, see for instance \cite{Davies,DaviesSimon}.  The Mehler kernel has the same short-time dimensional order as the heat kernel.  The equivalence between ultracontractive semigroup bounds and Nash-type inequalities, in the form of \cite[Theorem~II.5]{Coulhon}, therefore yields a Nash profile of the form
\begin{equation*}\label{eq:DH}
 D_H(x)\asymp c_nx^{2/n}.
\end{equation*}
This is the starting Nash inequality to which the Bernstein subordination results of Gentil--Maheux and Schilling--Wang \cite{GentilMaheux,SchillingWang} apply.  At the same time, $\sigma(H)=\{2|\alpha|+n:\alpha\in\mathbb N_0^n\}$, so $\inf\sigma(H)=n$.  Thus Hermite has both a Euclidean short-time Nash scale and a positive spectral bottom.

For the same three Bernstein functions, the subordinated Nash profiles are
\begin{align*}
 g(\lambda)=\lambda^\alpha &: \quad D_{g,H}(x)\asymp x^{2\alpha/n},\\
 g(\lambda)=\log(1+\lambda) &: \quad D_{g,H}(x)\asymp\log(1+c_nx^{2/n}),\\
 g(\lambda)=\frac{\lambda}{1+\lambda} &: \quad D_{g,H}(x)\asymp\frac{c_nx^{2/n}}{1+c_nx^{2/n}}.
\end{align*}
These formulas describe the Nash/high-energy part exactly as in the Laplacian case.  The large-time $L^2$ behavior is nevertheless stronger because of the gap:
\begin{equation*}\label{eq:Hgap}
 \|f(t)\|_2\le e^{-\sigma g(n)t}\|f_0\|_2
\end{equation*}
for the pure equation, and also for the transport equation when $\nabla\cdot u=0$.  In particular,
\[
 \begin{array}{c|c|c}
 g(\lambda)&D_{g,H}(x)&L^2\text{-decay from the gap}\\ \hline
 \lambda^\alpha&\asymp x^{2\alpha/n}&e^{-\sigma n^\alpha t}\\[1mm]
 \log(1+\lambda)&\asymp\log(1+c_nx^{2/n})&(1+n)^{-\sigma t}\\[1mm]
 \lambda/(1+\lambda)&\asymp\dfrac{c_nx^{2/n}}{1+c_nx^{2/n}}&e^{-\sigma n/(1+n)t}.
 \end{array}
\]
Thus the same Bernstein profile that controls the short-time Nash mechanism is eventually superseded by exponential decay coming from the bottom of the Hermite spectrum.

\subsection{The Ornstein--Uhlenbeck operator}
Let $L_{OU}=-\Delta+x\cdot\nabla$ on $L^2(\gamma)$.  The starting point is the classical Gaussian logarithmic Sobolev inequality (see \cite{Bakry}).  Its super-Poincar\'e/Nash-type reformulation for the Ornstein--Uhlenbeck semigroup is recalled explicitly in \cite[Section~4.4]{GentilMaheux}.  With the normalization adopted here, this mechanism may be encoded by
\begin{equation*}\label{eq:DOU}
 D_{OU}(x)=\frac12\log x,
 \qquad x\ge1,
\end{equation*}
with the convention $D_{OU}(x)=0$ for $0<x\le1$. By the subordination estimates above, the normalized representative of the high-energy subordinated Nash profile is
\begin{equation*}\label{eq:DOUg}
 D_{g,OU}(x)\asymp g\!\left(\frac12\log x\right),\qquad x\to\infty.
\end{equation*}
Thus, in the high-energy regime, the three representative profiles are:
\begin{align*}
 g(\lambda)=\lambda^\alpha &: \quad D_{g,OU}(x)\asymp\left(\frac12\log x\right)^\alpha,\\
 g(\lambda)=\log(1+\lambda) &: \quad D_{g,OU}(x)\asymp\log\!\left(1+\frac12\log x\right),\\
 g(\lambda)=\frac{\lambda}{1+\lambda} &: \quad D_{g,OU}(x)\asymp\frac{\frac12\log x}{1+\frac12\log x}.
\end{align*}
The last profile saturates, while the first two remain unbounded.

\newpage
\begin{figure}[t]
\centering
\includegraphics[width=.78\textwidth]{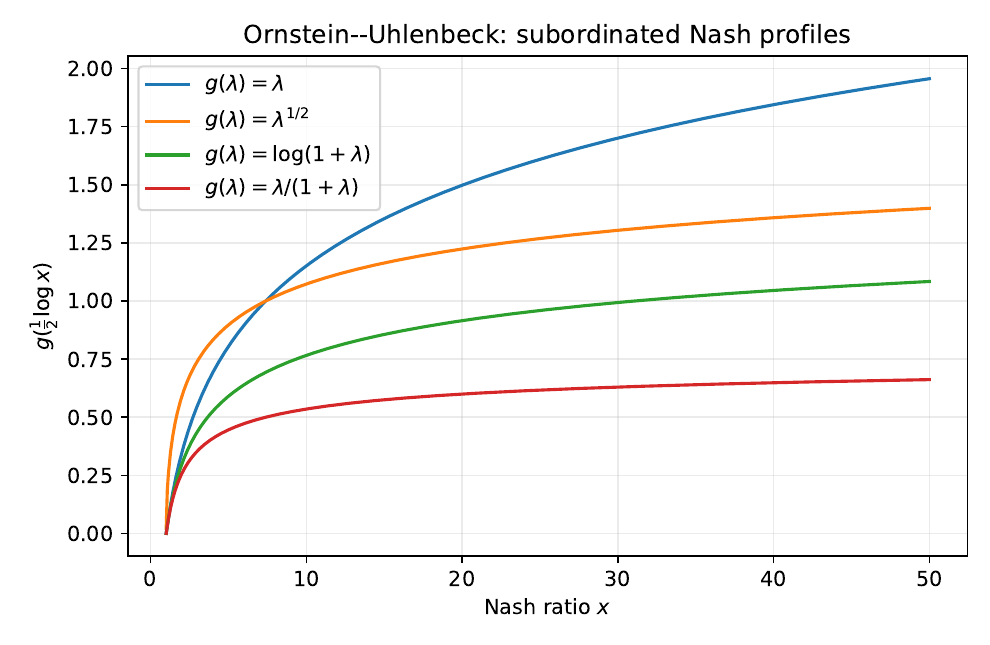}
\caption{Normalized Ornstein--Uhlenbeck profiles obtained from $D_{OU}(x)=\frac12\log x$. We plot $g(\frac12\log x)$ for four representative Bernstein functions, with $\alpha=1/2$ in the fractional case.}
\label{fig:ou-profiles}
\end{figure}

Figure~\ref{fig:ou-profiles} illustrates the same trichotomy in the Gaussian geometry. Since the base Nash variable is now logarithmic, fractional subordination gives a fractional power of $\log x$, logarithmic subordination produces the slower iterated-logarithmic growth, while the bounded Bernstein function again yields a saturating profile.
In this sense the base operator fixes the Nash geometry and the Bernstein function determines how that geometry is transformed at high energy.

The reference measure is Gaussian, so the transport cancellation is
\[
 \nabla\cdot(\rho_\gamma u)=0.
\]
Moreover $\sigma(L_{OU})=\{0,1,2,\ldots\}$.  On the mean-zero subspace the spectral gap is $1$ and, provided the Gaussian mean is preserved,
\begin{equation*}\label{eq:OUgap}
 \|f(t)\|_{L^2(\gamma)}\le e^{-\sigma g(1)t}\|f_0\|_{L^2(\gamma)}.
\end{equation*}
Hence
\[
 \begin{array}{c|c|c}
 g(\lambda)&D_{g,OU}(x)&\text{mean-zero }L^2\text{-decay}\\ \hline
 \lambda^\alpha&\asymp(\tfrac12\log x)^\alpha&e^{-\sigma t}\\[1mm]
 \log(1+\lambda)&\asymp\log(1+\tfrac12\log x)&2^{-\sigma t}\\[1mm]
 \lambda/(1+\lambda)&\asymp\dfrac{\frac12\log x}{1+\frac12\log x}&e^{-\sigma t/2}.
 \end{array}
\]
This example is qualitatively different from the Laplacian: the natural Nash variable is logarithmic, and the invariant probability measure gives a spectral-gap regime after the mean has been removed.

The three examples also separate the Nash mechanism from the spectral one. The figures above visualize how the Bernstein function modifies the Nash geometry, whereas the spectral bottom determines the ultimate $L^2$ behavior.  In particular, Laplacian and Hermite have the same local dimensional Nash profile but radically different large-time behavior because $0\in\sigma(-\Delta)$ whereas $\inf\sigma(H)>0$.

\section*{Declaration of Generative AI Use}

During the preparation of this work, the authors used ChatGPT (OpenAI, GPT-6) to assist with the review of mathematical proofs and the improvement of English language and clarity. The authors reviewed and edited the output as needed and take full responsibility for the content of the published article.


\end{document}